\documentclass[11pt]{article}
\usepackage{amsmath, amsthm, amssymb}
\usepackage{booktabs}
\title{On $k$th-Power-Free Binomial Coefficients}
\author{Emily Boyajian}
\date{December 2026}
\theoremstyle{plain}
\newtheorem{theorem}{Theorem}[section]
\newtheorem{lemma}[theorem]{Lemma}
\newtheorem{conjecture}[theorem]{Conjecture}
\theoremstyle{definition}
\newtheorem{definition}[theorem]{Definition}

\DeclareMathOperator{\lcm}{lcm}

\begin{document}

\maketitle

\begin{abstract}
We prove that for positive integers $n$ and $k$, all binomial coefficients $\binom{n}{m}$ ($0 \leq m \leq n$) are $k$th-power-free if and only if the coprime-to-$p$ part of $n+1$ is less than $p^k$ for all primes $p$. Furthermore, defining $f(k)$ to be the maximal $n$ satisfying this condition, we show that $f(k)$ lies within the strict bounds $(\sqrt{30})^{k-2} - 1 < f(k) < (\sqrt{30})^k - 1$. Finally, we demonstrate how to efficiently compute $f(k)$.
\end{abstract}

\section{Introduction and main results}

Square-free binomial coefficients have been studied extensively over the past few decades. In a 1996 paper~\cite{granville1996}, Andrew Granville and Olivier Ramar\'e proved Paul Erd\H{o}s's conjecture that the central binomial coefficient $\binom{2n}{n}$ is never square-free for $n > 4$, and showed that $\binom{n}{m}$ is square-free for all $0 \leq m \leq n$ if and only if $n \in \{1, 2, 3, 5, 7, 11, 23\}$.

However, there has been comparatively little research on $k$th-power-free binomial coefficients for arbitrary values of $k$. In this paper, we determine necessary and sufficient conditions such that $\binom{n}{m}$ is $k$th-power-free for all $0 \leq m \leq n$. Also, we show that for every positive integer $k$, there exists a maximal $n$ such that all the binomial coefficients $\binom{n}{m}$ are $k$th-power-free. Finally, we establish strict upper and lower bounds on this maximal $n$.

\begin{definition}\label{def:powerfree}
Let $n$ and $k$ be positive integers. Then $n$ is $k$th-power-free if it is not divisible by any perfect $k$th power greater than $1$. Equivalently, $n$ is $k$th-power-free if there is no prime $p$ such that $p^k$ divides $n$.
\end{definition}

\begin{definition}\label{def:exponent}
For a positive integer $n$ and a prime $p$, the exponent of $p$ in $n$ is the greatest integer $d$ such that $p^d$ divides $n$. In this paper, we use $\nu_p(n)$ to denote the exponent of $p$ in $n$.
\end{definition}

\begin{lemma}\label{lem:lcm}
    Let $a_1, \ldots, a_j$ be positive integers. Then $a_1, \ldots, a_j$ are all $k$th-power-free if and only if $\lcm(a_1, \ldots, a_j)$ is $k$th-power-free.
\end{lemma}

\begin{proof}
It is a well-known fact that the exponent of a prime $p$ in the least common multiple of a set of integers is equal to the maximum exponent of $p$ over all numbers in the set. Therefore, we have \[\nu_p(\lcm(a_1, \ldots, a_j)) = \max(\nu_p(a_1), \ldots, \nu_p(a_j)).\]

Next, recall that each $a_i$ is $k$th-power-free if and only if $\nu_p(a_i) < k$ for all primes $p$. Combining this statement with the previous equation, it follows that $a_1, \ldots, a_j$ are all $k$th-power-free if and only if \[\nu_p(\lcm(a_1, \ldots, a_j)) = \max(\nu_p(a_1), \ldots, \nu_p(a_j)) < k\] for all primes $p$.

Also, $\lcm(a_1, \ldots, a_j)$ is $k$th-power-free if and only if $\nu_p(\lcm(a_1, \ldots, a_j)) < k$ for all primes $p$. By transitivity, it follows that $a_1, \ldots, a_j$ are all $k$th-power-free if and only if $\lcm(a_1, \ldots, a_j)$ is $k$th-power-free, completing the proof.
\end{proof}

\begin{theorem}[Farhi~\cite{farhi2009}]\label{thm:farhi}
For all positive integers $n$, the following identity is true: \[\lcm\left\{\binom{n}{0}, \binom{n}{1}, \ldots, \binom{n}{n}\right\} = \frac{\lcm(1, 2, \ldots, n, n+1)}{n+1}.\]
\end{theorem}

Farhi's proof relies on Kummer's theorem, which states that the exponent of $p$ in $\binom{n}{m}$ is equal to the number of carries when adding $m$ and $(n-m)$ in base $p$. 

\begin{definition}
\label{def:coprimepart}
For a positive integer $n$ and a prime $p$, the coprime-to-$p$ part of $n$ is the greatest divisor of $n$ that is coprime to $p$. Equivalently, the coprime-to-$p$ part of $n$ is equal to $n/p^{\nu_p(n)}$. In this paper, we use $n_{p'}$ to denote the coprime-to-$p$ part of $n$.
\end{definition}

\begin{theorem}\label{thm:condition}
Let $n$ and $k$ be positive integers. Then $\binom{n}{m}$ is $k$th-power-free for all $0 \leq m \leq n$ if and only if $(n+1)_{p'} < p^k$ for all primes $p$.
\end{theorem}

\begin{proof}
By Lemma~\ref{lem:lcm} and Theorem~\ref{thm:farhi}, it follows that $\binom{n}{m}$ is $k$th-power-free for all $0 \leq m \leq n$ if and only if \[\lcm\left\{\binom{n}{0}, \binom{n}{1}, \ldots, \binom{n}{n}\right\} = \frac{\lcm(1, 2, \ldots, n, n+1)}{n+1}\] is $k$th-power-free.

Equivalently, $\binom{n}{m}$ is $k$th-power-free for all $0 \leq m \leq n$ if and only if \[\nu_p\left(\frac{\lcm(1, 2, \ldots, n, n+1)}{n+1}\right) < k\] for all primes $p$.

The exponent of a prime $p$ in a quotient of two integers is equal to the difference between the exponents of $p$ in the numerator and the denominator. Therefore, we can write the previous inequality as \[\nu_p(\lcm(1, 2, \ldots, n, n+1)) - \nu_p(n+1) < k.\]

Now $\nu_p(\lcm(1, 2, \ldots, n, n+1))$ is the greatest integer $d$ such that $p^d \leq n+1$, and this integer is precisely $\lfloor \log_p(n+1) \rfloor$. Therefore, the previous inequality becomes \[\lfloor \log_p(n+1) \rfloor - \nu_p(n+1) < k.\]

Next, if $\lfloor \log_p(n+1) \rfloor - \nu_p(n+1) < k$, then $\lfloor \log_p(n+1) \rfloor - \nu_p(n+1) \leq k - 1$ (since both sides of the inequality are integers), so $\log_p(n+1) - \nu_p(n+1) < (\lfloor \log_p(n+1) \rfloor - \nu_p(n+1)) + 1 \leq k$. Conversely, if $\lfloor \log_p(n+1) \rfloor - \nu_p(n+1) \geq k$, then $\log_p(n+1) - \nu_p(n+1) \geq \lfloor \log_p(n+1) \rfloor - \nu_p(n+1) \geq k$. Therefore, $\lfloor \log_p(n+1) \rfloor - \nu_p(n+1) < k$ if and only if \[\log_p(n+1) - \nu_p(n+1) < k.\]

Taking the base $p$ exponent of both sides of this inequality, we have \[\frac{n+1}{p^{\nu_p(n+1)}} < p^k.\]

The left side of the inequality is precisely $(n+1)_{p'}$. Therefore, $\binom{n}{m}$ is $k$th-power-free for all $0 \leq m \leq n$ if and only if $(n+1)_{p'} < p^k$ for all primes $p$, completing the proof.

\end{proof}

\begin{theorem}\label{thm:upperbound}
Let $n$ and $k$ be positive integers, and suppose that $\binom{n}{m}$ is $k$th-power-free for all $0 \leq m \leq n$. Then $n+1 < (\sqrt{30})^k$.
\end{theorem}

\begin{proof}
We write $n+1 = 2^a 3^b 5^c u$, where $u$ is relatively prime to $2$, $3$, and $5$. Then $\nu_2(n+1) = a$, $\nu_3(n+1) = b$, and $\nu_5(n+1) = c$. We get the following expressions for the coprime-to-$p$ parts of $n+1$:

\begin{align*}
    (n+1)_{2'} &= \frac{n+1}{2^{\nu_2(n+1)}} = \frac{2^a 3^b 5^c u}{2^a} = 3^b 5^c u,\\
    (n+1)_{3'} &= \frac{n+1}{3^{\nu_3(n+1)}} = \frac{2^a 3^b 5^c u}{3^b} = 2^a 5^c u,\\
    (n+1)_{5'} &= \frac{n+1}{5^{\nu_5(n+1)}} = \frac{2^a 3^b 5^c u}{5^c} = 2^a 3^b u.
\end{align*}

By Theorem~\ref{thm:condition}, we must have $(n+1)_{p'} < p^k$ for all primes $p$, so $3^b 5^c u < 2^k$, $2^a 5^c u < 3^k$, and $2^a 3^b u < 5^k$. Multiplying, we get \[3^b 5^c u \cdot 2^a 5^c u \cdot 2^a 3^b u < 2^k \cdot 3^k \cdot 5^k.\]

Simplifying both sides of the inequality, we get \[2^{2a}3^{2b}5^{2c}u^3 < 30^k.\]

Recalling that $n+1 = 2^a 3^b 5^c u$, we rewrite the inequality as \[(n+1)^2 u < 30^k.\]

Since $u$ is a positive integer, we have $(n+1)^2 \leq (n+1)^2 u$. By transitivity, we have $(n+1)^2 < 30^k$. Taking the square root of both sides, we get \[n+1 < (\sqrt{30})^k.\]
\end{proof}

\begin{theorem}\label{thm:lowerbound}
For every positive integer $k$, there exists $n > (\sqrt{30})^{k-2} - 1$ such that $\binom{n}{m}$ is $k$th-power-free for all $0 \leq m \leq n$.
\end{theorem}

\begin{proof}
We proceed by construction, defining the integers $\alpha$, $\beta$, and $\gamma$ as \[\alpha = \left\lfloor k \log_2\left(\frac{\sqrt{30}}{2}\right) \right\rfloor, \quad \beta = \left\lfloor k \log_3\left(\frac{\sqrt{30}}{3}\right) \right\rfloor, \quad \gamma = \left\lfloor k \log_5\left(\frac{\sqrt{30}}{5}\right) \right\rfloor.\]

Because $\log_2(\frac{\sqrt{30}}{2})$, $\log_3(\frac{\sqrt{30}}{3})$, and $\log_5(\frac{\sqrt{30}}{5})$ are all irrational numbers, the following strict inequalities are true: \[\alpha < k \log_2\left(\frac{\sqrt{30}}{2}\right), \quad \beta < k \log_3\left(\frac{\sqrt{30}}{3}\right), \quad \gamma < k \log_5\left(\frac{\sqrt{30}}{5}\right).\]

Taking the exponents of these inequalities, we get \[2^\alpha < \left(\frac{\sqrt{30}}{2}\right)^k, \quad 3^\beta < \left(\frac{\sqrt{30}}{3}\right)^k, \quad 5^\gamma < \left(\frac{\sqrt{30}}{5}\right)^k.\]

Next, we write $n = 2^\alpha 3^\beta 5^\gamma - 1$. Then the coprime-to-$p$ parts of $n+1$ satisfy the following inequalities:

\begin{align*}
    (n+1)_{2'} &= 3^\beta 5^\gamma < \left(\frac{\sqrt{30}}{3}\right)^k \left(\frac{\sqrt{30}}{5}\right)^k = \left(\frac{30}{15}\right)^k = 2^k,\\
    (n+1)_{3'} &= 2^\alpha 5^\gamma < \left(\frac{\sqrt{30}}{2}\right)^k \left(\frac{\sqrt{30}}{5}\right)^k = \left(\frac{30}{10}\right)^k = 3^k,\\
    (n+1)_{5'} &= 2^\alpha 3^\beta < \left(\frac{\sqrt{30}}{2}\right)^k \left(\frac{\sqrt{30}}{3}\right)^k = \left(\frac{30}{6}\right)^k = 5^k.
\end{align*}

Also, for all primes $p\geq 7$, the coprime-to-$p$ part of $n+1$ satisfies the inequality \[(n+1)_{p'} = 2^\alpha 3^\beta 5^\gamma < \left(\frac{\sqrt{30}}{2}\right)^k \left(\frac{\sqrt{30}}{3}\right)^k \left(\frac{\sqrt{30}}{5}\right)^k = (\sqrt{30})^k < p^k.\]

We have shown that $(n+1)_{p'} < p^k$ for all primes $p$. It follows by Theorem~\ref{thm:condition} that $\binom{n}{m}$ is $k$th-power-free for all $0 \leq m \leq n$.

Also, the following strict inequalities are true \[\alpha > k \log_2\left(\frac{\sqrt{30}}{2}\right) - 1, \quad \beta > k \log_3\left(\frac{\sqrt{30}}{3}\right) - 1, \quad \gamma > k \log_5\left(\frac{\sqrt{30}}{5}\right) - 1\]

Taking the exponents of these inequalities, we get \[2^\alpha > \frac{1}{2} \cdot \left(\frac{\sqrt{30}}{2}\right)^k, \quad 3^\beta > \frac{1}{3} \cdot \left(\frac{\sqrt{30}}{3}\right)^k, \quad 5^\gamma > \frac{1}{5} \cdot \left(\frac{\sqrt{30}}{5}\right)^k.\]

Multiplying the inequalities together, we get \[n+1 = 2^\alpha 3^\beta 5^\gamma > \frac{1}{2} \cdot \left(\frac{\sqrt{30}}{2}\right)^k \cdot \frac{1}{3} \cdot \left(\frac{\sqrt{30}}{3}\right)^k \cdot \frac{1}{5} \cdot \left(\frac{\sqrt{30}}{5}\right)^k = \frac{1}{30} \cdot (\sqrt{30})^k.\]

Finally, subtracting $1$ from both sides, we have \[n > \frac{1}{30} \cdot (\sqrt{30})^k - 1 = (\sqrt{30})^{k-2} - 1.\]

\end{proof}

Let $f(k)$ denote the greatest positive integer $n$ such that $\binom{n}{m}$ is $k$th-power-free for all $0 \leq m \leq n$. Combining Theorem~\ref{thm:upperbound} and Theorem~\ref{thm:lowerbound}, we get the following strict bounds on $f(k)$: \[(\sqrt{30})^{k-2} - 1 < f(k) < (\sqrt{30})^k - 1.\]

\section{Exact computation of $f(k)$ and open questions}

Throughout this section, $f(k)$ denotes the greatest positive integer $n$ such that all binomial coefficients $\binom{n}{m}$ are $k$th-power-free. By determining additional constraints on the prime factorization of $f(k) + 1$, we reduce the number of possible values of $f(k)$, enabling quick computation of $f(k)$ even when $k$ is large.

\begin{theorem}\label{thm:primefactorization}
Let $k$ be a positive integer, and write $f(k) + 1 = 2^a 3^b 5^c u$ where $u$ is relatively prime to $2$, $3$, and $5$. Then $a$, $b$, $c$, and $u$ are subject to the following inequalities:
\begin{align*}
    k \log_2\left(\frac{\sqrt{30}}{2}\right) - \log_2(30) < a &< k \log_2\left(\frac{\sqrt{30}}{2}\right) + \log_2(30),\\
    k \log_3\left(\frac{\sqrt{30}}{3}\right) - \log_3(30) < b &< k \log_3\left(\frac{\sqrt{30}}{3}\right) + \log_3(30),\\
    k \log_5\left(\frac{\sqrt{30}}{5}\right) - \log_5(30) < c &< k \log_5\left(\frac{\sqrt{30}}{5}\right) + \log_5(30),\\
    u &< 900.
\end{align*}
\end{theorem}

\begin{proof}
By Theorem~\ref{thm:lowerbound}, we have $2^a 3^b 5^c u = f(k) + 1 > (\sqrt{30})^{k-2}$. Dividing by the inequalities $3^b 5^c u < 2^k$, $2^a 5^c u < 3^k$, and $2^a 3^b u < 5^k$, we get
\begin{align*}
    2^a &= \frac{2^a 3^b 5^c u}{3^b 5^c u} > \frac{(\sqrt{30})^{k-2}}{2^k} = \frac{1}{30} \cdot \left(\frac{\sqrt{30}}{2}\right)^k,\\
    3^b &= \frac{2^a 3^b 5^c u}{2^a 5^c u} > \frac{(\sqrt{30})^{k-2}}{3^k} = \frac{1}{30} \cdot \left(\frac{\sqrt{30}}{3}\right)^k,\\
    5^c &= \frac{2^a 3^b 5^c u}{2^a 3^b u} > \frac{(\sqrt{30})^{k-2}}{5^k} = \frac{1}{30} \cdot \left(\frac{\sqrt{30}}{5}\right)^k.
\end{align*}

Taking the logarithms of these equations, we get the lower bounds on $a$, $b$, and $c$ from the theorem statement.

Next, we return to the inequalities $3^b 5^c u < 2^k$, $2^a 5^c u < 3^k$, and $2^a 3^b u < 5^k$. Taking the pairwise products of these inequalities, we get $2^{2a} 3^b 5^c u^2 < 15^k$, $2^a 3^{2b} 5^c u^2 < 10^k$, and $2^a 3^b 5^{2c} u^2 < 6^k$. Because $u \geq 1$, it follows that $2^{2a} 3^b 5^c u < 15^k$, $2^a 3^{2b} 5^c u < 10^k$, and $2^a 3^b 5^{2c} u < 6^k$. Next, we divide by the inequality $2^a 3^b 5^c u > (\sqrt{30})^{k-2}$, giving us

\begin{align*}
    2^a &= \frac{2^{2a} 3^b 5^c u}{2^a 3^b 5^c u} < \frac{15^k}{(\sqrt{30})^{k-2}} = 30 \cdot \left(\frac{\sqrt{30}}{2}\right)^k,\\
    3^b &= \frac{2^a 3^{2b} 5^c u}{2^a 3^b 5^c u} < \frac{10^k}{(\sqrt{30})^{k-2}} = 30 \cdot \left(\frac{\sqrt{30}}{3}\right)^k,\\
    5^c &= \frac{2^a 3^b 5^{2c} u}{2^a 3^b 5^c u} < \frac{6^k}{(\sqrt{30})^{k-2}} = 30 \cdot \left(\frac{\sqrt{30}}{5}\right)^k.
\end{align*}

Again, we take the logarithms of these equations, giving us the upper bounds on $a$, $b$, and $c$ from the theorem statement.

Finally, we prove the upper bound on $u$. Multiplying the inequalities $3^b 5^c u < 2^k$, $2^a 5^c u < 3^k$, and $2^a 3^b u < 5^k$ together, we get $2^{2a} 3^{2b} 5^{2c} u^3 < 30^k$. We divide by the square of the inequality $2^a 3^b 5^c u > (\sqrt{30})^{k-2}$, giving us \[u = \frac{2^{2a} 3^{2b} 5^{2c} u^3}{(2^a 3^b 5^c u)^2} < \frac{30^k}{((\sqrt{30})^{k-2})^2} = \frac{30^k}{30^{k-2}} = 900.\]

Thus $u < 900$, completing the proof.

\end{proof}

With these restrictions on $a$, $b$, $c$, and $u$, we can determine the exact value of $f(k)$ using a grid search. Given an ordered tuple $(a, b, c, u)$, we write $n = 2^a 3^b 5^c u - 1$, and check whether $(n+1)_{p'} < p^k$ for $p \in \{2, 3, 5\}$. If so, multiplying these three inequalities gives $(n+1)^2 u < 30^k$ (as in the proof of Theorem~\ref{thm:upperbound}), and therefore $(n+1)_{p'} \leq n+1 < (\sqrt{30})^k < p^k$ for all primes $p \geq 7$. Then by Theorem~\ref{thm:condition}, all the binomial coefficients $\binom{n}{m}$ are $k$th-power-free. For a given value of $k$, we iterate over all ordered tuples $(a, b, c, u)$ of non-negative integers within the bounds from Theorem~\ref{thm:primefactorization} and with $\gcd(u, 30) = 1$, obtaining the maximum $n = 2^a 3^b 5^c u - 1$ satisfying this condition.

Furthermore, for large values of $k$, we can avoid integer overflow or excessive computational time by using the logarithms of the inequalities $(n+1)_{p'} < p^k$. More precisely, we check whether $b \ln 3 + c \ln 5 + \ln u < k \ln 2$, $a \ln 2 + c \ln 5 + \ln u < k \ln 3$, and $a \ln 2 + b \ln 3 + \ln u < k \ln 5$ for each tuple $(a, b, c, u)$, and maximize $a \ln 2 + b \ln 3 + c \ln 5 + \ln u$.

Table~\ref{tab:fvalues} gives $f(k)$ for $1 \leq k \leq 12$, as well as other key values of $k$. In particular, $k = 15, 137, 597$ are the least values such that $f(k) + 1$ is divisible by $13$, $7$, and $11$ respectively. Also, $k = 31\,426$ is the least value such that $f(k) < (\sqrt{30})^{k-1}$.

\begin{table}[htbp]
\centering
\caption{Prime factorization of $f(k) + 1$ and values of $f(k)$ for selected $k$}
\label{tab:fvalues}
\begin{tabular}{clr}
\toprule
$k$ & Factorization of $f(k) + 1$ & $f(k)$ \\
\midrule
$1$  & $2$              & $1$ \\
$2$  & $2^3 \cdot 3$      & $23$ \\
$3$  & $2^4 \cdot 3$      & $47$ \\
$4$  & $2^6 \cdot 3^2$    & $575$ \\
$5$  & $2^6 \cdot 3^3$    & $1\,727$ \\
$6$  & $2^9 \cdot 3^3$    & $13\,823$ \\
$7$  & $2^{11} \cdot 3^3$ & $55\,295$ \\
$8$  & $2^{12} \cdot 3^4$ & $331\,775$ \\
$9$  & $2^{14} \cdot 3^4$ & $1\,327\,103$ \\
$10$ & $2^{15} \cdot 3^5$ & $7\,962\,623$ \\
$11$ & $2^{16} \cdot 3^6$ & $47\,775\,743$ \\
$12$ & $2^{16} \cdot 3^6 \cdot 5$ & $238\,878\,719$ \\
$15$ & $2^{20} \cdot 3^7 \cdot 13$ & $29\,812\,064\,255$ \\
$137$ & $2^{198} \cdot 3^{74} \cdot 5^7 \cdot 7$ & $\approx 4.45 \times 10^{100}$\\
$597$ & $2^{866} \cdot 3^{326} \cdot 5^{33} \cdot 11$ & $\approx 2.19 \times 10^{440}$\\
$31\,426$ & $2^{45\,675} \cdot 3^{17\,219} \cdot 5^{1\,780}$ & $\approx 1.83 \times 10^{23\,209}$\\
\bottomrule
\end{tabular}
\end{table}

To conclude the paper, we pose two conjectures that remain open.

\begin{conjecture}\label{conj:strongerlowerbound}
There exists a real number $s < 2$ such that for all positive integers $k$, we have $f(k) > (\sqrt{30})^{k-s} - 1$.
\end{conjecture}

It is possible that the optimal $s$ satisfying this condition is close to $1$, as $f(k) > (\sqrt{30})^{k-1.02} - 1$ for all $1 \leq k \leq 10^6$. However, the lower bound $f(k) > (\sqrt{30})^{k-1} - 1$ does not hold for all $k$, with the smallest counterexample being $f(31\,426) \approx (\sqrt{30})^{31\,424.993} < (\sqrt{30})^{31\,425}$.

\begin{conjecture}\label{conj:uvalues}
Let $k$ be a positive integer, and write $f(k) + 1 = 2^a 3^b 5^c u$, where $u$ is relatively prime to $2$, $3$, and $5$. Then $u \in \{1, 7, 11, 13\}$.
\end{conjecture}

This conjecture holds for all $1 \leq k \leq 10^6$.

\end{document}